\documentclass[11pt,a4paper]{article}
\usepackage[T1]{fontenc}
\usepackage{lmodern}
\usepackage{amsmath,amsthm,amssymb}
\usepackage[margin=30mm,footskip=12mm]{geometry}
\usepackage{microtype}
\usepackage{tikz}
\usepackage{booktabs}
\usepackage{hyperref}
\definecolor{ink}{RGB}{25,67,89}
\definecolor{lower}{RGB}{0,94,126}
\definecolor{upper}{RGB}{155,70,21}
\hypersetup{pdftitle={1324-avoiding is not P-recursive},
  pdfauthor={Rong-Hua Wang and Michael X.X. Zhong},
  pdfsubject={Permutation patterns and critical moments},
  pdfkeywords={1324 avoidance, P-recursiveness, D-finiteness, critical moments},
  bookmarksnumbered=true,colorlinks=true,linkcolor=ink,citecolor=ink,urlcolor=ink}
\newtheorem{theorem}{Theorem}
\newtheorem{proposition}[theorem]{Proposition}
\newtheorem{corollary}[theorem]{Corollary}
\newtheorem{lemma}[theorem]{Lemma}
\theoremstyle{definition}
\newtheorem*{example}{Example}
\newcommand{\Av}{\operatorname{Av}}
\newcommand{\U}{\mathsf{U}}
\newcommand{\D}{\mathsf{D}}
\newcommand{\PP}{\mathsf{P}}
\newcommand{\QQ}{\mathsf{Q}}
\newcommand{\loops}{\mathcal L}
\newcommand{\halfloops}{\mathcal H}
\newcommand{\pref}{\mathcal P}
\newcommand{\bal}{\mathcal B}
\newcommand{\wt}{\operatorname{wt}}
\newcommand{\emp}{\varnothing}
\newcommand{\words}[1]{\mathsf{#1}}
\newcommand{\logscale}[1]{\log #1\,\log\log #1}
\newcommand{\secname}[1]{Section~\ref{#1}}

\begin{document}
\pdfbookmark[0]{1324-avoiding is not P-recursive}{title}
\begin{center}
  {\LARGE\bfseries\boldmath $1324$-avoiding is not P-recursive\par}
  \vspace{1.05em}
  {\large Rong-Hua Wang\par}
  \smallskip
  {\small School of Mathematical Sciences, Tiangong University,\\
  Tianjin 300387, PR China\\
  \href{mailto:wangronghua@tiangong.edu.cn}{\texttt{wangronghua@tiangong.edu.cn}}\par}
  \vspace{.8em}
  {\large Michael X.X. Zhong\par}
  \smallskip
  {\small School of Mathematical Sciences, Tianjin University of Technology,\\
  Tianjin 300384, PR China\\
  \href{mailto:zhong.m@tjut.edu.cn}{\texttt{zhong.m@tjut.edu.cn}}\par}
\end{center}

\begin{abstract}
Let $a_n$ denote the number of permutations of length $n$ avoiding
the pattern $1324$. We prove that the sequence $(a_n)_{n\ge0}$ is
not P-recursive. Equivalently, its ordinary generating function
$A(x)=\sum_{n\ge0}a_nx^n$ is not D-finite. B\'ona's injection
bounds $a_n$ by the number of skew indecomposable $1324$-avoiders
of length $n+1$. We encode these permutations as walks carrying
an ordered list of colours. By estimating the probability that
the colour counts on the two sides of a cut match, we obtain
$a_nR^n\le \exp(-c\log n\,\log\log n)$ for some $c>0$ and all
sufficiently large $n$, where $R$ is the radius of convergence
of $A$. Consequently, every derivative of $A$ has a finite left
limit at $R$, which rules out D-finiteness by a criterion of
Bell and Mishna. We also prove that, for every integer $q\ge1$,
the $q$ series $\sum_{n\ge0}a_{qn+r}x^{qn+r}$, $0\le r<q$,
are algebraically independent over $\mathbb C(x)$.
\end{abstract}

\section{Introduction}

A permutation \emph{contains} a pattern $\tau$ if some subsequence
of its entries has the same relative order as $\tau$, and
\emph{avoids} $\tau$ otherwise. Thus $\pi=\pi_1\cdots\pi_n$ avoids
$1324$ if there are no indices $i<j<k<l$ with
$\pi_i<\pi_k<\pi_j<\pi_l$. Write $\Av_n(\tau)$ for the set of
permutations of length $n$ avoiding $\tau$. Two patterns are
\emph{Wilf-equivalent} if their avoidance counts agree for every $n$.
The resulting equivalence classes are called \emph{Wilf classes}.

Knuth's analysis of sorting with a single stack \cite{Knuth}
provides a classical example. The sortable permutations are precisely the
$231$-avoiders, counted by the Catalan numbers. In fact, all six
patterns of length three are Wilf-equivalent. Simion and Schmidt
\cite{SS} gave a direct bijection between the $123$- and
$132$-avoiders and studied simultaneous avoidance of patterns of
length three. At length four, the work of West \cite{West90,West95}
and Stankova \cite{Sta94,Sta96} gives exactly three Wilf classes,
represented by $1234$, $1342$ and $1324$. For a broader account
see B\'ona \cite[Chapters~4 and~5]{Book}.

A sequence $(b_n)_{n\ge0}$ is \emph{P-recursive} if there are
polynomials $p_0,\ldots,p_d\in\mathbb C[n]$, not all zero, such that
$\sum_{j=0}^d p_j(n)b_{n+j}=0$ for all sufficiently large $n$.
Equivalently, by Stanley \cite[Theorem~1.5]{Stanley}, its ordinary
generating function
\[
                         B(x)=\sum_{n\ge0}b_nx^n
\]
is \emph{D-finite}, meaning that $\sum_{j=0}^s q_j(x)B^{(j)}(x)=0$
for some polynomials $q_0,\ldots,q_s\in\mathbb C[x]$, not all zero.

In 1990 Gessel \cite{Gessel} proved that the number of permutations
avoiding an increasing pattern of any fixed length is P-recursive.
He also suggested that P-recursiveness might extend to more general
restrictions on subsequences \cite[Section~10]{Gessel}. In 1996
Noonan and Zeilberger \cite[p.~382]{NZ}
conjectured that the avoidance sequence of every finite set of
patterns is P-recursive. They made the same conjecture for
prescribed numbers of occurrences of the patterns.

At length four, Gessel's theorem covers $1234$. In 1997 B\'ona
\cite{B1342} found an algebraic, hence D-finite, generating function
for $1342$-avoiders. This left only the Wilf class of $1324$.
In 2003 Marinov and Radoi\v{c}i\'{c} \cite{MR} used a generating
tree to count $1324$-avoiders through length $20$. The children of
an avoider are obtained by inserting a new maximum in all positions
that preserve avoidance. The resulting recurrence uses auxiliary
labels and leaves P-recursiveness open.

In their report on the 2005 Permutation Patterns conference,
Elder and Vatter \cite[Section~2]{EV} attribute to Zeilberger the
conjecture that the sequence counting $1324$-avoiders is not
P-recursive. Thus $1324$ would be a counterexample to the more
general conjecture he had made with Noonan.

In 2015 Garrabrant and Pak \cite[Theorem~1.2]{GP} disproved the
general conjecture by encoding computations of two-stack automata
with large sets of forbidden patterns of length $80$. Their
construction left the single-pattern case open. They singled out
$1324$ as a possible counterexample \cite[Section~10.4]{GP}, and
in his 2018 ICM survey Pak \cite[Section~2.6]{Pak} explicitly
asked whether one forbidden pattern suffices.

The asymptotics suggest an approach. For $1234$, Regev
\cite{Regev} proved that
\[
                |\Av_n(1234)|\sim c\,9^n n^{-4}\qquad(c>0).
\]
By Arratia \cite{Arratia} and Marcus and Tardos \cite{MT},
$\lambda=\lim_{n\to\infty}|\Av_n(1324)|^{1/n}$ exists and is finite.
By reversal, the bound of Albert, Elder, Rechnitzer, Westcott
and Zabrocki \cite{AERWZ} for $4231$ gives $\lambda\ge9.47$.
Bevan, Brignall, Elvey Price and Pantone \cite[Sections~2--3]{BBEP}
obtained bounds by arranging the points of a $1324$-avoider in
a descending staircase of cells and studying how adjacent cells
interleave. Frankl\'in \cite{Franklin} used walks on insertion graphs.

What remains after we divide $|\Av_n(1324)|$ by $\lambda^n$?
Conway and Guttmann \cite{CG} analysed the counts through length
$36$. Conway, Guttmann and Zinn-Justin \cite{CGZ} extended the
computation to length $50$, strengthening the evidence for
\[
       |\Av_n(1324)|\sim B\lambda^n\nu^{\sqrt n}n^\gamma,
       \qquad B>0,\quad 0<\nu<1 .
\]
As Garrabrant and Pak \cite[Section~10.4]{GP} observed, the
stretched exponential factor $\nu^{\sqrt n}$ would rule out
P-recursiveness.

In 2020 B\'ona \cite[Section~7]{Bona20} identified $1324$ and
$4231$ as the shortest patterns left open by his nonrationality
theorem. In 2026 he settled the case of $1324$, and hence also
$4231$, by constructing an injection from $1324$-avoiders of
length $n$ into \emph{skew indecomposable} $1324$-avoiders of
length $n+1$ \cite[Theorem~1.1]{Bona}. A nonempty permutation
is skew indecomposable if every cut into two nonempty parts
leaves some entry on the left smaller than some entry on the
right. We recall the corresponding decomposition in
\secname{sec:skew}.

B\'ona also proved that the generating function for $1324$-avoiders
takes a value less than $2$ at its radius of convergence.
By Pringsheim's theorem \cite[Theorem~IV.6]{FS} this point is
singular, and the finite value excludes a pole, ruling out
rationality. Kleiner and Mansour \cite{KM} improved the bound
to $1.49933$, and a draft by Noel \cite{Noel} proposes $4/3$.

We settle the recurrence question for $1324$. Write
\[
 a_n=|\Av_n(1324)|,\qquad
 A(x)=\sum_{n\ge0}a_nx^n=1+x+2x^2+6x^3+23x^4+103x^5+\cdots .
\]

\begin{theorem}\label{thm:main}
The sequence $(a_n)_{n\ge0}$ is not P-recursive.
Equivalently, $A(x)$ is not D-finite over $\mathbb C(x)$.
\end{theorem}

This confirms the conjecture attributed to Zeilberger in
\cite{EV} and answers Pak's question \cite{Pak} with a shortest
possible pattern. By reversal and the Wilf classification, only
$1324$ and $4231$ at length four give non-P-recursive sequences.

Let $R=1/\lambda$ be the radius of convergence of $A$. B\'ona's
bound $A(R)<2$ suggests asking which derivatives also have finite
limits at $R$. For $1234$, Regev's formula \cite{Regev} gives
finite limits at $1/9$ through order two, whereas the third
derivative diverges by comparison with the harmonic series.
For $1324$ we prove finiteness at \emph{every} order by showing
that $a_nR^n$ decays faster than any inverse power of $n$.
All logarithms are natural.

\begin{theorem}\label{thm:decay}
We have $0<R<1$ and
\begin{equation}\label{eq:rate}
 \liminf_{n\to\infty}\frac{-\log(a_nR^n)}{\logscale{n}}
              \ge \frac{1}{2\log(1/R)} .
\end{equation}
In particular, for every real $p\ge0$,
\begin{equation}\label{eq:moments}
                    \sum_{n\ge1}n^p a_n R^n<\infty .
\end{equation}
\end{theorem}

The following criterion connects \eqref{eq:moments} to D-finiteness.
Here $x\to\rho^-$ means that real $x$ approaches $\rho$ from
below, and $F^{(0)}=F$.

\begin{lemma}[Bell and Mishna {\cite[Corollary~3.3]{BM}}]\label{lem:BM}
Let $F(x)=\sum_{n\ge0}b_nx^n$ have nonnegative integer coefficients
and radius of convergence $0<\rho<\infty$. If $F$ is D-finite
over $\mathbb Q(x)$, then for some integer $k\ge0$,
\[
                       \lim_{x\to\rho^-}F^{(k)}(x)=+\infty .
\]
\end{lemma}

\begin{proof}[Proof of Theorem~\ref{thm:main} from Theorem~\ref{thm:decay}]
The coefficients of each derivative are nonnegative, so monotone
convergence gives, for every integer $k\ge0$,
\[
  A^{(k)}(R^-):=\lim_{x\to R^-}A^{(k)}(x)
     = k!\sum_{n\ge k}\binom nk a_n R^{n-k}<\infty ,
\]
where the inequality follows from $k!\binom nk\le n^k$ for
$n\ge1$ and \eqref{eq:moments} with $p=k$.
Lemma~\ref{lem:BM} therefore rules out D-finiteness over
$\mathbb Q(x)$ and hence over $\mathbb C(x)$. Indeed, for fixed
order and degree bounds, the coefficients of a differential
equation for $A$ solve a homogeneous linear system over $\mathbb Q$
in finitely many unknowns. Its rank is unchanged over $\mathbb C$.
\end{proof}

To see why B\'ona's injection helps, start with the first entry
of a skew indecomposable $1324$-avoider. Repeatedly extend the set
to the shortest initial segment containing it, alternating between
decreasing value order and position order. The first extension gives
B\'ona's first cell \cite[Section~2]{Bona}. Skew indecomposability
ensures that we reach every entry, since the two orders have no
proper nonempty initial segment in common. In \secname{sec:encoding}
we encode each group of new entries by an ordered forest as in
Gu \cite{Gu}, then merge the traversals into one walk carrying
a list of colours.

The list ends empty, so the steps after a cut determine how many
entries of each colour must be present there. In \secname{sec:decay}
we delete the steps that added these entries and weight their
reinsertions so that the counts are independent. Matching a
prescribed count $k\ge1$ costs a factor $O(k^{-1/2})$. Short
detours that preserve the list let us find many large counts
\emph{at the same cut}. Outside a family of small total weight,
we obtain at least $c\log n$ factors of size at most
$(\log n)^{-1/2+o(1)}$ for some $c>0$, explaining the scale in \eqref{eq:rate}.

In \secname{sec:further} we sharpen \eqref{eq:rate} (Corollary~\ref{cor:stronger}).
We then show that $R$ is the only singularity on the circle of
convergence and deduce algebraic independence of the series
obtained by grouping exponents modulo $q$ (Corollary~\ref{cor:sections}).

\section{From permutations to walks}\label{sec:encoding}

\subsection{Reduction to a single skew block}\label{sec:skew}

The \emph{skew sum} of nonempty permutations
$\alpha=\alpha_1\cdots\alpha_r$ and $\beta=\beta_1\cdots\beta_s$
is obtained by adding $s$ to each entry of $\alpha$ and appending $\beta$,
\[
   \alpha\ominus\beta
      =(\alpha_1+s)\cdots(\alpha_r+s)\,\beta_1\cdots\beta_s .
\]
A \emph{skew cut} is a cut between consecutive positions
at which every entry on the left exceeds every entry on the right.
A nonempty permutation is \emph{skew indecomposable} if it has
no skew cut, or equivalently if it cannot be written as such a
skew sum. For example, $3412=12\ominus12$, whereas $351624$ is
skew indecomposable since its first entry is smaller than its last.

Split the permutation at all its skew cuts and replace the entries
of each piece by their ranks within it. The resulting permutations
are the \emph{skew blocks} in the terminology of B\'ona
\cite{Bona20,Bona}.
This gives the unique expression of a nonempty permutation as
a skew sum of skew indecomposable permutations. For the general
decomposition see Albert and Atkinson \cite{AA} and Vatter
\cite[Proposition~3.10 of the preprint]{Vatter}.

Let $I_n$ count skew indecomposable $1324$-avoiders of length $n$
and put $I(x)=\sum_{n\ge1}I_nx^n$. An occurrence of $1324$ cannot
cross a skew cut since its first entry is smaller than its last.
Thus a permutation avoids $1324$ if and only if each of its skew
blocks does. Summing over the number of blocks, including zero
for the empty permutation, gives \cite[Section~1]{Bona}
\begin{equation}\label{eq:skew}
                      A(x)=\sum_{q\ge0}I(x)^q=\frac1{1-I(x)} .
\end{equation}

B\'ona's injection \cite[Theorem~1.1 and Sections~2--4]{Bona}
combines all the blocks into one at the cost of a single extra
entry. He superimposes their staircases and inserts a new first
entry in such a way that the original list of blocks can be
recovered. This gives the first inequality below, and inclusion
gives the second.
\begin{equation}\label{eq:bona}
                  a_n\le I_{n+1}\le a_{n+1}\qquad(n\ge0).
\end{equation}
Since $A(x)$ and $(A(x)-1)/x$ both have radius $R$, coefficient
comparison gives the same radius for $I(x)/x$. By the first
inequality in \eqref{eq:bona}, it suffices to prove
\eqref{eq:rate} with $I_{n+1}R^n$ in place of $a_nR^n$.

\subsection{The walk and its four steps}\label{sec:walk}

A \emph{state} is a pair $(h,L)$, where $h\in\mathbb Z$ is the
height and $L$ is a finite ordered list of integers called
\emph{colours}. Colours may repeat. We write the oldest entry
on the left and denote the empty list by $\emp$.

A \emph{walk} of length $N\ge0$ is a sequence of states
$(H_0,L_0),\ldots,(H_N,L_N)$ in which each transition is one
of the four steps below. In the table $(h,L)$ denotes the state
immediately before the step.
\begin{center}
\begin{tabular}{@{}ccp{0.66\linewidth}@{}}
\toprule
Step & New height & Action on $L$\\
\midrule
$\U$ & $h+1$ & Leave $L$ unchanged.\\
$\D$ & $h-1$ & Leave $L$ unchanged.\\
$\PP$ & $h$ & Append $h$ at the right end of $L$ (a \emph{push}).\\
$\QQ$ & $h$ & Delete the rightmost $h+1$ (a \emph{pop}).
This is allowed only if such an entry exists and no $h$ lies
to its right.\\
\bottomrule
\end{tabular}
\end{center}
To test a pop, scan $L$ from right to left until reaching a colour
in $\{h,h+1\}$. The pop succeeds precisely when the scan finds
$h+1$ first. For example, at height $0$ a pop changes
$(1,0,1,2)$ to $(1,0,2)$. A second pop at this height is blocked
by the $0$, even though a $1$ remains.

Given an initial state, a word in $\{\U,\D,\PP,\QQ\}$ is
\emph{legal} if all its steps can be performed in order. It then
determines a unique walk. We draw the walk by joining the points
$(s,H_s)$ for $0\le s\le N$. We call $\U$ and $\D$ the
\emph{vertical steps} since they change the height. The
\emph{horizontal steps} $\PP$ and $\QQ$ have the same effect on
height and are distinguished by their labels.

We call a walk with $L_0=\emp$ a \emph{prefix}. Each pop
in a prefix is matched to the push that supplied the deleted
entry. We call this pair an \emph{arc} of that colour. Two arcs
\emph{cross} if their endpoints alternate in the step sequence.

A prefix is \emph{balanced} if $L_N=\emp$. A balanced prefix is
a \emph{loop} if $H_N=H_0$, and a \emph{half-line loop} if in
addition $H_s\ge H_0$ for every $s$. We write $\halfloops$ for
the family of half-line loops with a fixed starting height.
Adding the same integer to every height and every colour preserves
all four rules. We use $H_0=-1$ in the bijection and $H_0=0$
when counting loops in \secname{sec:decay}.

For instance, starting at $(-1,\emp)$, the word $\words{UPDQ}$
gives the successive states
\[
 (-1,\emp)\xrightarrow{\U}(0,\emp)
 \xrightarrow{\PP}(0,(0))\xrightarrow{\D}(-1,(0))
 \xrightarrow{\QQ}(-1,\emp).
\]
After $\words{UPD}$ the walk has returned to its initial height
with one entry still on the list. The final $\QQ$ closes the arc
of colour $0$ and completes the half-line loop.

\begin{proposition}[Walk encoding]\label{prop:bijection}
The skew indecomposable $1324$-avoiders of length $n+1$ are in
bijection with the half-line loops of length $2n$.
\end{proposition}

\begin{figure}[htbp]
\centering
\begin{tikzpicture}[font=\small,line join=round,line cap=round]
 \begin{scope}[x=.54cm,y=.54cm]
  \fill[lower!7] (1.5,3.5) rectangle (6.5,6.5);
  \fill[upper!8] (1.5,.5) rectangle (6.5,2.5);
  \foreach \i in {1,...,6}{
    \draw[black!18,very thin] (.5,\i)--(6.5,\i);
    \draw[black!18,very thin] (\i,.5)--(\i,6.5);
    \node[left,font=\footnotesize] at (.48,\i) {\i};
  }
  \draw[black!60] (.5,.5) rectangle (6.5,6.5);
  \draw[black!60,densely dashed] (1.5,.5)--(1.5,6.5)
       (.5,3.5)--(6.5,3.5) (.5,2.5)--(6.5,2.5);
  \foreach \x/\l in {1/z,2/a,3/b,4/c,5/d,6/e}
     \node[below] at (\x,.42) {$\l$};
  \fill (1,3) circle (2.4pt);
  \foreach \x/\y in {2/5,4/6,6/4} \fill[lower] (\x,\y) circle (2.6pt);
  \foreach \x/\y in {3/1,5/2}
     \fill[upper] (\x-.15,\y-.15) rectangle (\x+.15,\y+.15);
  \node[font=\footnotesize,lower] at (5.8,5.85) {$C_0$};
  \node[font=\footnotesize,upper] at (2.18,1.90) {$C_1$};
 \end{scope}
 \begin{scope}[shift={(5.25cm,1.60cm)},x=.805cm,y=.75cm]
  \foreach \y in {-1,0,1}{
   \draw[black!25,thin] (0,\y)--(10,\y);
   \node[left,font=\footnotesize] at (-.1,\y) {$\y$};
  }
  \foreach \i in {0,...,10}{
    \draw[black!14,very thin] (\i,-1)--(\i,1);
    \node[font=\scriptsize] at (\i,-1.94) {\i};
  }
  \foreach \x/\y/\z/\col in {1.5/0/1.88/lower,6.5/-1/1.88/lower,
                        3.5/1/2.52/upper,8.5/0/2.52/upper}
     \draw[\col!70,densely dotted] (\x,\y)--(\x,\z);
  \draw[lower,line width=1pt] (1.5,1.70)--(1.5,1.88)--(6.5,1.88)--(6.5,1.70);
  \draw[upper,line width=1pt] (3.5,2.34)--(3.5,2.52)--(8.5,2.52)--(8.5,2.34);
  \node[left,lower,font=\footnotesize] at (1.41,1.88) {$0$};
  \node[right,upper,font=\footnotesize] at (8.59,2.52) {$1$};
  \draw[line width=.9pt] (0,-1)--(1,0)--(2,0)--(3,1)--(4,1)
                    --(5,0)--(6,-1)--(7,-1)--(8,0)--(9,0)--(10,-1);
  \draw[lower,line width=1.8pt] (1,0)--(2,0) (6,-1)--(7,-1);
  \draw[upper,line width=1.8pt] (3,1)--(4,1) (8,0)--(9,0);
  \foreach \x/\y in {0/-1,1/0,2/0,3/1,4/1,5/0,6/-1,7/-1,8/0,9/0,10/-1}
    \fill (\x,\y) circle (1.4pt);
  \foreach \i/\op in {1/U,2/P,3/U,4/P,5/D,6/D,7/Q,8/U,9/Q,10/D}
     \node at (\i-.5,-1.45) {$\mathsf{\op}$};
  \node[left,font=\scriptsize] at (-.1,-1.94) {$s$};
 \end{scope}
\end{tikzpicture}
\caption{The permutation $351624$ and its loop, drawn from height
$-1$. The first point is $z$. The brackets indicate the matched
step pairs $(2,7)$ and $(4,9)$, of colours $0$ and $1$ respectively.
At step $7$ the pop at $-1$ removes $0$ from the list $(0,1)$.
The more recent $1$ does not obstruct it.}
\label{fig:example}
\end{figure}
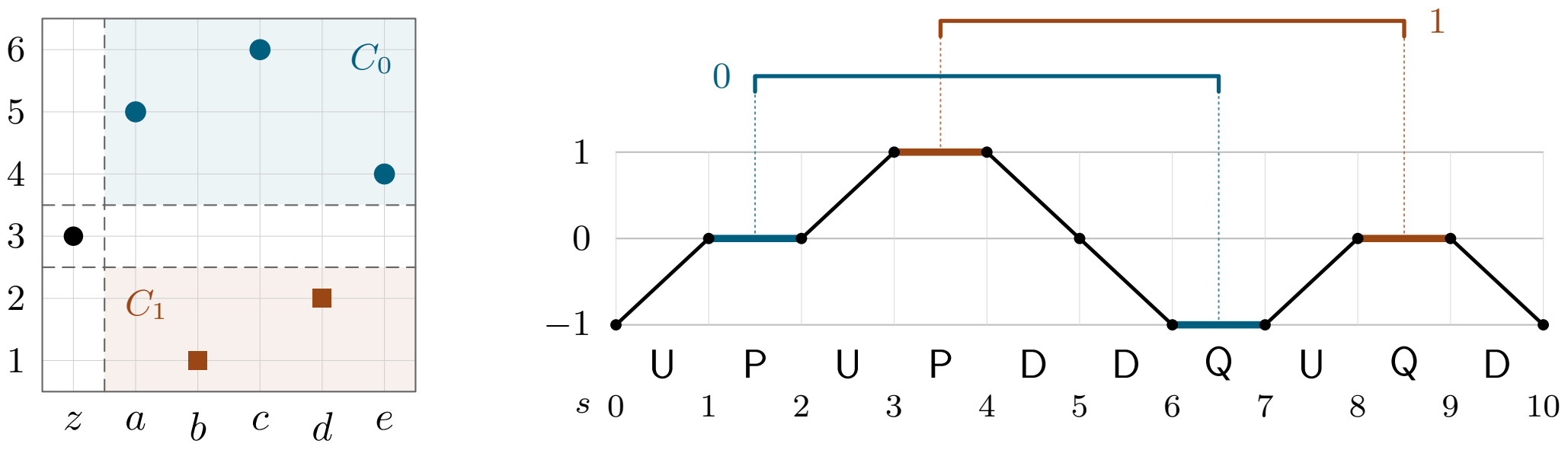

To see why the pop rule encodes avoidance, we first divide the
permutation into staircase cells, following the approach of Bevan,
Brignall, Elvey Price and Pantone \cite[Sections~2--3]{BBEP}.
As in Gu's construction \cite{Gu}, an ordered forest describes
the points of each cell. We merge the traversals of all these
forests into one word. A forbidden pattern then corresponds to
a crossing of two matched pairs, precisely the crossing that
would prevent a pop. Figure~\ref{fig:example} illustrates the
construction for $351624$.

\subsection{Staircase cells and ordered forests}\label{sec:cells}

The singleton corresponds to the empty loop. For a skew
indecomposable permutation $\pi$ of length $n+1>1$, let $X$ list
its points $(j,\pi_j)$ by position and $Y$ by decreasing value.
The $Y$-rank of the $j$th point in $X$ is $n+2-\pi_j$. Reading
these ranks in $X$ therefore changes the pattern $1324$ into
$4231$. Exchanging $X$ and $Y$ inverts the rank permutation and
preserves this avoidance condition because $4231$ is self-inverse.

For either order, a \emph{prefix} means the set of its first
$k$ points for some $k$. A proper nonempty
prefix common to $X$ and $Y$ would give a skew cut, since
the first $k$ positions would contain the $k$ largest values
for some $1\le k\le n$. Starting with the first point $z$ of $X$,
put $S_{-1}=\{z\}$. For $i\ge0$, let $S_i$ be the shortest prefix
containing $S_{i-1}$ in $Y$ for even $i$ and in $X$ for odd $i$.
Each inclusion is strict until all points have been reached,
since equality would give a common prefix. The new points
$C_i=S_i\setminus S_{i-1}$ form the $i$th \emph{cell}. We allow
empty cells after the last nonempty one.

Thus $S_0=\{z\}\cup C_0$ is B\'ona's first cell
\cite[Section~2]{Bona}. His subsequent cells are the longest
initial segments avoiding $132$ and $213$ alternately. For
$3142$ his cells are $34$ and $12$, whereas our rule gives
$z=3$, $C_0=\{4\}$, $C_1=\{1\}$ and $C_2=\{2\}$, identifying
points by value.

As in B\'ona \cite[Section~2]{Bona}, we read adjacent cells
alternately by position and by decreasing value. We refine his
words of cell indices by recording the individual points.
Let $W_{-1}$ list $C_0$ in $Y$. For $i\ge0$ let
$W_i$ list $C_i\cup C_{i+1}$ in $X$ for even $i$ and in $Y$ for
odd $i$. On that axis $W_i$ is the segment between the ends of
$S_{i-1}$ and $S_{i+1}$. Since $S_0$ ends at $z$ in $Y$, we obtain
\begin{equation}\label{eq:axes}
             X=z\,W_0 W_2 W_4\cdots,\qquad
             Y=W_{-1}\,z\,W_1 W_3 W_5\cdots .
\end{equation}
Each nonempty $W_i$ with $i\ge0$ ends in $C_i$. Indeed, when
$C_{i+1}\ne\emp$, minimality forces $S_{i+1}$ to end in
$S_i\setminus S_{i-1}$, and otherwise $W_i$ lists only $C_i$.

Conversely, given nonempty cells $C_0,\ldots,C_d$ and words as
in \eqref{eq:axes} with these endings, the shortest prefixes
recover the cells. The first is $W_{-1}z$. On each subsequent
axis the last point needed to include $C_i$ is the end of $W_i$,
so the prefix extends from $S_{i-1}$ through precisely $W_i$.
Every nonempty common prefix contains $z$ and hence all successive
extensions. This proves skew indecomposability.

For $351624$ in Figure~\ref{fig:example}, $X=zabcde$ and
$Y=caezdb$. To include $z$ in a prefix of $Y$ we must take
$caez$. Since this set contains $e$, the next prefix in $X$
must include all six points. Thus
\[
 C_0=\{a,c,e\},\quad C_1=\{b,d\},\qquad
 W_{-1}=cae,\quad W_0=abcde,\quad W_1=db .
\]

Each cell $C_i$ now comes with two orders. Call the order in
$W_{i-1}$ \emph{incoming} and the order in $W_i$ \emph{outgoing}.
For a $1324$-avoider the incoming ranks read in outgoing order
avoid $231$. Indeed, the last point of $S_i$ on the incoming axis
belongs to $S_{i-1}$. It follows $C_i$ on that axis and precedes
$C_i$ on the other. Prepending it to a $231$ would give $4231$.

An \emph{ordered forest} is a sequence of rooted trees in which
the children of each vertex are ordered. A vertex with no children
is a \emph{leaf}. We visit the trees from left to right and
recursively visit the children of each vertex in their given order.
We record the vertex before visiting its children in \emph{preorder}
and after visiting them in \emph{postorder}.
We show that a unique such forest has the incoming order as
postorder and the outgoing order as preorder.

Suppose the first point in outgoing order has incoming rank $r$.
The $r-1$ smaller ranks must precede all larger ones, or $r$ begins a $231$.
Make the point of rank $r$ the first root. Recursion on the
smaller ranks gives its child subtrees, and recursion on the
larger ranks gives the remaining trees. Both choices are forced
by the two traversals. Conversely, in any forest a $231$ starting
at the first root would need a larger rank before a smaller one.
A $231$ omitting the root cannot straddle the two blocks, since
its last rank is smallest. Induction gives avoidance.
Two vertices in distinct branches have the same order in both
traversals. Thus the vertices whose order is reversed are
precisely the ancestor--descendant pairs.

For $351624$, restrict $W_{i-1}$ and $W_i$ to $C_i$ to obtain
the two orders below. The rank column gives the incoming ranks
read in outgoing order. The roots are drawn at the top.
\nopagebreak[4]
\begin{center}
\begin{tabular}{@{}ccccc@{}}
\toprule
Cell & Incoming order & Outgoing order & Ranks & Forest\\
\midrule
$C_0$ & $cae$ & $ace$ & $213$ &
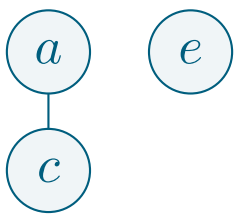
\begin{tikzpicture}[baseline=-.5ex,x=.94cm,y=.80cm,
  every node/.style={circle,draw=lower,fill=lower!6,text=lower,
                      minimum size=5.5mm,inner sep=0pt,font=\small}]
  \path[use as bounding box] (-.43,-1.01) rectangle (1.43,1.01);
  \draw[lower] (0,.49)--(0,-.49);
  \node at (0,.49) {$a$}; \node at (0,-.49) {$c$};
  \node at (1,.49) {$e$};
\end{tikzpicture}\\
$C_1$ & $bd$ & $db$ & $21$ &
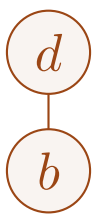
\begin{tikzpicture}[baseline=-.5ex,x=.94cm,y=.80cm,
  every node/.style={circle,draw=upper,fill=upper!6,text=upper,
                      minimum size=5.5mm,inner sep=0pt,font=\small}]
  \path[use as bounding box] (-.43,-1.01) rectangle (1.43,1.01);
  \draw[upper] (.5,.49)--(.5,-.49);
  \node at (.5,.49) {$d$}; \node at (.5,-.49) {$b$};
\end{tikzpicture}\\
\bottomrule
\end{tabular}
\end{center}
In $C_0$ the first root $a$ has incoming rank $2$. The smaller
rank belongs to $c$, which becomes its only child. The larger
rank belongs to $e$, which starts a second tree.

It remains to decide which interleavings of neighbouring forests
are allowed. Bevan et al.\ \cite[Proposition~3.3]{BBEP} describe
a forbidden configuration of arches for two adjacent cells.
We give the corresponding test in terms of subtrees.

Call $W_i$ for $i\ge0$ a \emph{strip}. It interleaves the preorder
of $C_i$ with the postorder of $C_{i+1}$. For a vertex $v$ in
either cell, let $l_v,r_v$ be the first and last positions in
the strip occupied by its subtree, including $v$. Thus $a\in C_i$
occurs at $l_a$ and $b\in C_{i+1}$ occurs at $r_b$.

\begin{lemma}\label{lem:strip}
With the forest orders just described, avoidance is equivalent
to forbidding, in every strip $W_i$, vertices $a\in C_i$ and
$b\in C_{i+1}$ with
\begin{equation}\label{eq:strip}
                           l_b<l_a<r_b<r_a .
\end{equation}
\end{lemma}
\begin{proof}
An occurrence of $4231$ using $z$ would start there in $X$ and
leave a $231$ in $C_0$. Otherwise its endpoints have opposite
orders, with both middle points between them on both axes.
By \eqref{eq:axes} cells at distance at least two have the same
order on both axes. If the endpoints share a cell, every other
cell lies outside their interval on at least one axis, forcing
a $231$ in that cell. Thus the endpoints are in adjacent cells,
and the strip contains all four points by contiguity.

Read the strip on its own axis, using self-inverseness of $4231$.
On the other axis $C_i$ precedes
$C_{i+1}$. Three points in $C_i$ would give ranks $2,3,1$ in
preorder, and three in $C_{i+1}$ would give $4,2,3$ in postorder,
a $312$ whose inverse is $231$. This leaves the cell sequence
$C_{i+1},C_i,C_{i+1},C_i$. Each same-cell pair is oppositely
ordered on the axes. Hence the second point $a$ is an ancestor
of the fourth, and the third $b$ an ancestor of the first.
Taking the first point of the subtree of $b$ and the last of
that of $a$ gives \eqref{eq:strip}. Conversely these four
positions have ranks $4,2,3,1$ by the same comparisons.
\end{proof}

For example, in the strip $W_0=abcde$ of $351624$ the subtrees
rooted at $a$ and $d$ occupy positions $\{1,3\}$ and $\{2,4\}$.
Their intervals overlap, but $l_a<l_d<r_a<r_d$ is allowed.
The order in \eqref{eq:strip} would require the subtree in
$C_1$ to start first.

\subsection{Merging the forest contours}

Each vertex of $C_i$ occurs in $W_{i-1}$ and $W_i$, once in each
traversal order. We track both appearances by opening a parenthesis
when we enter the vertex and closing it when we leave. In a
depth-first traversal of $C_i$ from left to right, give the opening
the label $o_i=2i+1$ and the closing the label $c_i=2i$.
The resulting \emph{contour} is a Dyck word, a balanced word of
parentheses in which no prefix has more closings than openings.

We seek a single word containing all these contours. Its
\emph{projection} onto a set of labels is the subword obtained by
deleting all other labels. For consecutive labels we prescribe
the following projections.
\begin{itemize}
\item On $\{c_i,o_i\}$ take the contour of $C_i$. Its openings
follow preorder and its closings follow postorder.
\item On $\{o_i,c_{i+1}\}$ take $W_i$, writing $o_i$ for points
of $C_i$ and $c_{i+1}$ for points of $C_{i+1}$.
\end{itemize}
We identify the $k$th occurrence of a label in one projection
with its $k$th occurrence in the other. Parenthesis
matching recovers each forest, and the closings of $C_0$ supply
$W_{-1}$. The projections leave some freedom in how to interleave
distant labels. Bounding each downward jump removes this freedom.

\begin{lemma}\label{lem:joint}
There is a unique word $w=w_1\cdots w_{2n}$ realizing all these
projections and satisfying
\begin{equation}\label{eq:step}
                       w_{j+1}\ge w_j-1 .
\end{equation}
\end{lemma}
\begin{proof}
A common reading exists. Starting at label zero, insert each
successive label in its prescribed gaps among copies of the
preceding label. No earlier label imposes a further constraint.
Thus the projections define a partial order on occurrences.

Read the least available label at each step, where an occurrence
is available once all its predecessors in the projections have
been read. A drop from $a$ to $b<a-1$ would mean that $b$ was
already available before $a$, since $a$ and $b$ share no projection.
This proves \eqref{eq:step}. Conversely, passing over the least
available $b$ requires choosing a label at least $b+2$. All unread
copies of $b+1$ must follow this $b$ in their common projection,
so \eqref{eq:step} would prevent any return to $b$.
\end{proof}

For $351624$ the labels are $0,1,2,3$. The forests and the strip
between them prescribe the following three projections.
\[
\begin{array}{ccl}
  \{0,1\} & 110010 & \text{contour of } C_0,\\
  \{1,2\} & 12121  & \text{strip } W_0=abcde,\\
  \{2,3\} & 3322   & \text{contour of } C_1 .
\end{array}
\]
Initially both $1$ and $3$ are available. We take $1$ first.
The first $0$ must wait for the second $1$, which must wait for
a $2$. Both copies of $3$ precede that $2$, so the first four
labels are $1332$. After the next $1$ we can choose between $0$
and $2$. Taking the smaller label
at each choice gives
\[
                  w=1\,3\,3\,2\,1\,0\,0\,2\,1\,0 .
\]
Moving the second $2$ just before the two consecutive zeros
preserves all three projections but creates a drop from $2$ to
$0$, forbidden by \eqref{eq:step}.

The strip endings in \secname{sec:cells} are equivalent to a final $c_0$. Indeed, the
last letter must be a closing, and a final $c_{i+1}$ would end
$W_i$ in $C_{i+1}$. Conversely, on the way from any $c_{i+1}$
to a final $c_0$, \eqref{eq:step} forces an intervening $o_i$.
Thus each nonempty $W_i$ ends in $C_i$, and the nonempty cells
form an initial interval.

The bound on downward jumps also lets us recognize the forbidden
configuration directly in the merged word.

\begin{lemma}\label{lem:cross}
The obstruction in \eqref{eq:strip} is equivalent to the presence
in $w$ of four occurrences in the order
\begin{equation}\label{eq:cross}
                    o_{i+1},\quad o_i,\quad c_{i+1},\quad c_i ,
\end{equation}
with the first matched to the third and the second to the fourth.
\end{lemma}
\begin{proof}
In \eqref{eq:strip}, $l_a$ opens $a$ and $r_b$ closes $b$.
The opening of $b$ precedes its first subtree closing at $l_b$,
and the closing of $a$ follows its last subtree opening at $r_a$.
This gives \eqref{eq:cross}.

Conversely, let $b,a$ be the vertices opened in \eqref{eq:cross}.
By \eqref{eq:step} the drop from $o_{i+1}$ to $o_i$ passes
through $c_{i+1}$, closing a proper descendant of $b$ before
$a$ opens. Likewise the drop from $c_{i+1}$ to $c_i$ passes
through $o_i$, opening a proper descendant of $a$ after $b$
closes. Projecting to $W_i$ gives \eqref{eq:strip}.
\end{proof}

\subsection{From the contour word to the walk}

\begin{proof}[Completion of the proof of Proposition~\ref{prop:bijection}]
Give $o_i$ height $i$ and $c_i$ height $i-1$. By \eqref{eq:step}
a decrease occurs only at consecutive letters $o_ic_i$, the
opening and closing of a leaf. Conversely, after a leaf opens,
$c_i$ is the only smaller label allowed. Another $o_i$ would
open a child, and a larger label would force another $o_i$
before $c_i$. Thus every leaf gives a consecutive pair.

\begin{center}
\begin{tabular}{@{}ll@{}}
 \toprule
 Contour events & Step\\
 \midrule
 Consecutive pair $o_i c_i$ & $\D$ from $i$ to $i-1$\\
 Other opening $o_i$ & $\PP$ at $i$\\
 Other closing $c_i$ & $\QQ$ at $i-1$\\
 \bottomrule
\end{tabular}
\end{center}
Start at $-1$ and read the table from left to right along the
word. Between successive events the required height can only
increase or stay the same, since each decrease has already been
encoded by a downstep. Thus there is a unique way to fill the
gaps, including the initial one, with upsteps. The final $c_0$
returns the walk to $-1$, its lowest height.

Within each colour a pop
takes the most recent unmatched push. At a pop of colour $i+1$
a later push of $i$ still present would give exactly the crossing
\eqref{eq:cross}, which cannot involve a consecutive pair.
Lemmas~\ref{lem:strip} and~\ref{lem:cross} thus ensure legality.
All entries are removed. With $f$ leaves the loop has $f$ steps
of each vertical type and $2(n-f)$ horizontal steps.

Conversely, take a half-line loop of length $2n>0$ from $-1$. It cannot
push at $-1$, since the matching pop would require height $-2$.
Omit upsteps and expand the other steps by the table. Each
colour gives a Dyck word and legality excludes \eqref{eq:cross}.
At height $h$ the possible labels are $2h+1$ and $2h+2$,
so \eqref{eq:step} holds between events of nondecreasing height
and also within each expanded downstep. The final downstep or
pop emits $c_0$.

A downstep must intervene between a push at $i$ and its pop
at $i-1$, so they cannot expand to consecutive letters.
Compression therefore recovers all steps, including the forced upsteps. Equal numbers
of upsteps and downsteps give $2n$ letters from $2n$ steps.
The projections recover the forests on $n$ vertices and the
strips with their required endings. Restoring $z$ in
\eqref{eq:axes} gives a skew indecomposable avoider by
Lemmas~\ref{lem:strip} and~\ref{lem:cross}. By Lemma~\ref{lem:joint}
its merged word is exactly the expansion.
\end{proof}

\begin{example}[The loop in Figure~\ref{fig:example}]
For $351624$, matching the openings and closings in each
forest identifies the point responsible for each event.
\[
\begin{array}{r@{\quad}*{10}{c}}
 \text{point} &a&d&b&b&c&c&a&d&e&e\\
 \text{event} &o_0&o_1&o_1&c_1&o_0&c_0&c_0&c_1&o_0&c_0\\
 \text{label} &1&3&3&2&1&0&0&2&1&0
\end{array}
\]
The leaves $b,c,e$ give downsteps. The openings of $a,d$ give
pushes at $0,1$ and their closings give pops at $-1,0$,
respectively. Before inserting the upsteps we have
$\words{PPDDQQD}$. We must climb from $-1$ to $0$ for the
first push, from $0$ to $1$ for the second, and from $-1$ to
$0$ for the second pop. This gives $\words{UPUPDDQUQD}$.
\end{example}

\begin{example}[Recovering a permutation from a loop]
Consider the loop $\words{UPDQ}$ from height $-1$ in
\secname{sec:walk}. Its push, downstep and pop expand to
$o_0$, $o_0c_0$ and $c_0$, respectively. The two openings
create a root $a$ and its child $b$ in $C_0$. Thus
$W_{-1}=ba$ and $W_0=ab$, giving $X=zab$ and $Y=baz$.
Assigning the values $3,2,1$ in order along $Y$ and reading
them along $X$ recovers $123$.

The table gives all three half-line loops of length four. We
name the vertices $a,b$ in increasing order of cell index and
in preorder within a cell.
\[
\begin{array}{ccccc}
\text{Loop} & w & X & Y & \pi\\ \hline
\words{UPDQ} & 1100 & zab & baz & 123\\
\words{UDUD} & 1010 & zab & abz & 132\\
\words{UUDD} & 3210 & zba & azb & 213
\end{array}
\]
In the second row both vertices are roots in $C_0$. In the
third row the first downstep gives $o_1c_1$ and the second
gives $o_0c_0$. Thus $b\in C_1$ precedes $a\in C_0$ in $W_0$,
which explains the order $X=zba$.
\end{example}

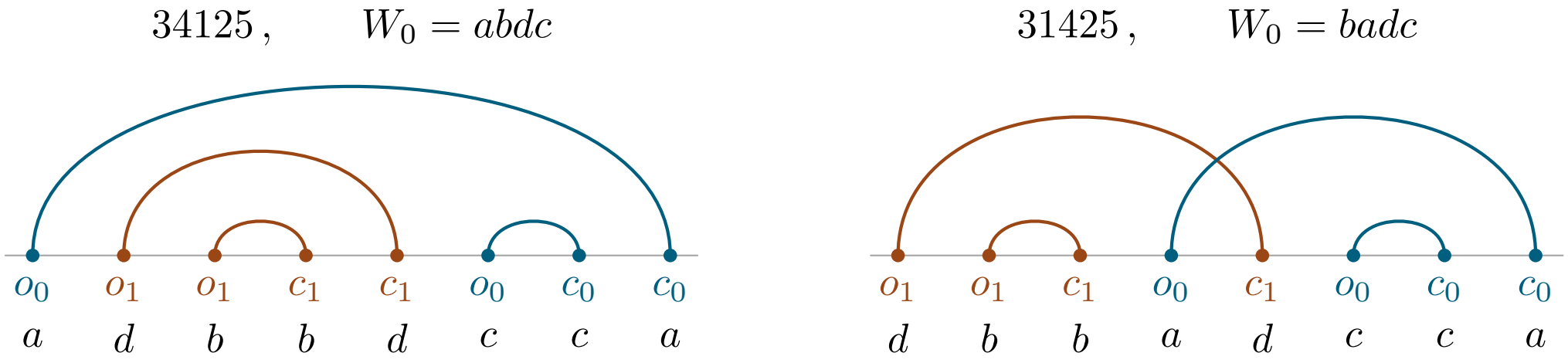
\begin{figure}[htbp]
\centering
\begin{tikzpicture}[x=.78cm,y=.85cm,line cap=round,line join=round,
                   font=\small]
  \foreach \x/\p/\w in {0/34125/abdc,9.5/31425/badc}{
    \begin{scope}[shift={(\x,0)}]
      \node at (4.5,2.3) {$\p\,,\qquad W_0=\w$};
      \draw[black!35,thin] (.70,0)--(8.30,0);
      \draw[lower,thick] (6,0) .. controls (6,.46) and (7,.46) .. (7,0);
    \end{scope}
  }
  \draw[lower,thick] (1,0) .. controls (1,2.27) and (8,2.27) .. (8,0);
  \draw[upper,thick] (2,0) .. controls (2,1.4) and (5,1.4) .. (5,0);
  \draw[upper,thick] (3,0) .. controls (3,.46) and (4,.46) .. (4,0);
  \foreach \x/\e/\p/\col in {1/o_0/a/lower,2/o_1/d/upper,3/o_1/b/upper,
              4/c_1/b/upper,5/c_1/d/upper,6/o_0/c/lower,7/c_0/c/lower,8/c_0/a/lower}{
    \fill[\col] (\x,0) circle (1.65pt);
    \node[\col] at (\x,-.34) {$\e$};
    \node at (\x,-.83) {$\p$};
  }
  \begin{scope}[shift={(9.5,0)}]
   \draw[upper,thick] (1,0) .. controls (1,1.86) and (5,1.86) .. (5,0);
   \draw[upper,thick] (2,0) .. controls (2,.46) and (3,.46) .. (3,0);
   \draw[lower,thick] (4,0) .. controls (4,1.86) and (8,1.86) .. (8,0);
   \foreach \x/\e/\p/\col in {1/o_1/d/upper,2/o_1/b/upper,3/c_1/b/upper,
              4/o_0/a/lower,5/c_1/d/upper,6/o_0/c/lower,7/c_0/c/lower,8/c_0/a/lower}{
     \fill[\col] (\x,0) circle (1.65pt);
     \node[\col] at (\x,-.34) {$\e$};
     \node at (\x,-.83) {$\p$};
   }
  \end{scope}
\end{tikzpicture}
\caption{Matched pairs in the joint contours of two permutations
with the same forests. On the left the pair for $a$ encloses
the pair for $d$. On the right the pairs for $d$ and $a$ cross
in the order forbidden by \eqref{eq:cross}.}
\label{fig:compare}
\end{figure}

\begin{example}[How a forbidden pattern stops a pop]
Take the two trees with edges $ac$ and $db$, rooted at $a$ and
$d$, respectively, and set $Y=cazdb$. In Figure~\ref{fig:compare},
changing $W_0$ from $abdc$ to $badc$ changes $34125$ into $31425$.
The subtree intervals $[1,4]$ and $[2,3]$ become $[2,4]$ and
$[1,3]$, so $l_d<l_a<r_d<r_a$. The entries $1,4,2,5$ form a
copy of $1324$. The two step words are $\words{UPUPDQDQ}$ and
$\words{UUPDPQDQ}$. At step $6$ the pop of colour $1$ succeeds
on $(0,1)$ and fails on $(1,0)$.
\end{example}

\section{The critical decay estimate}\label{sec:decay}

By Proposition~\ref{prop:bijection}, $I_{n+1}$ counts half-line
loops of length $2n$. Giving each step weight $t=\sqrt R$ makes
their total weight $I_{n+1}R^n$. Write $\wt(W)=t^{|W|}$ for a
walk of length $|W|$. We multiply weights for tuples and call
the sum of weights over a family its \emph{mass}.

The purely vertical half-line loops of length $2n$ are
\emph{Dyck paths}. They have $n$ upsteps and $n$ downsteps,
with at least as many upsteps as downsteps in every initial
segment. They are counted by the Catalan number $\binom{2n}{n}/(n+1)$
\cite[Example~I.16]{FS}. Thus $I_{n+1}$ lies between this number
and $4^{2n}$, the number of all step words. Since $I(x)/x$ has
radius $R$, we obtain
\begin{equation}\label{eq:growth}
     2\le \frac1t=\limsup_{n\to\infty} I_{n+1}^{1/(2n)}\le4,
       \qquad \sum_{W\in\halfloops}\wt(W)=\frac{I(R)}{R}.
\end{equation}
Grouping nonnegative terms by
length gives the second identity in $[0,+\infty]$. Finiteness will
follow from \eqref{eq:single} with $m=0$.

Cutting and reflecting a loop can take us below its initial
height. We therefore work with the family $\loops$ of all loops
on the integer line starting at zero. Every loop has even length
since pushes balance pops and upsteps balance downsteps. We first
bound the mass of pairs of prefixes without requiring their counts
to agree. In \secname{sec:match} we impose this extra condition.

\subsection{Bounding prefixes by two scans}\label{sec:scan}

Unless translated, prefixes start at zero. For a prefix $W$, let
$\Delta W$ be its final height minus its initial height and let
$p_i(W)$ count the entries of colour $i$ on its final list. Put
\[
      p(W)=(p_i(W))_{i\in\mathbb Z},\qquad
      |p(W)|=\sum_{i\in\mathbb Z}p_i(W),\qquad
      \pref_m=\{W: |p(W)|=m\}.
\]

Both bounds below allow arbitrary lengths. The second will apply
to the two parts of a loop after we reverse and reflect the right part.

\begin{proposition}[Prefix bounds]\label{prop:prefix}
For all nonnegative integers $m,l$,
\begin{align}
  \sum_{\substack{W\in\pref_m\\ \Delta W=0}}\wt(W)
                    &\le t^{-1},\label{eq:single}\\
  \sum_{\substack{W\in\pref_m,\ V\in\pref_l\\
                         \Delta W+\Delta V=0}}
                 \wt(W)\wt(V)&\le t^{-2} .\label{eq:double}
\end{align}
\end{proposition}

To use the loop estimate \eqref{eq:growth} we need a way to empty
the list of a prefix. We scan the same heights twice
in increasing order, first accumulating entries and then removing
them. The key is that we can choose the prefixes in the two scans
independently.

Label pushes and pops by colour, so $\PP_i$ acts at $i$ and
$\QQ_i$ at $i-1$. Suppressing vertical steps, read these
operations from left to right as partial functions on arbitrary
initial lists. The pop rule gives
\begin{equation}\label{eq:relations}
  \PP_i\QQ_i=1,\qquad
  \PP_i\QQ_{i+1}=0,\qquad
  \PP_i\QQ_j=\QQ_j\PP_i\quad(j\notin\{i,i+1\}).
\end{equation}
Here $1$ is the identity and $0$ is nowhere defined. In the
last equality a new $i$ neither supplies the required $j$ nor
blocks its removal. The equalities thus hold on both sides with
the same domains. In a prefix, process pops
in order, commuting each left past newer unmatched pushes until
it cancels its partner. Legality excludes the obstruction in
\eqref{eq:relations}. Thus on any initial list the same matches
hold and the prefix appends just its unmatched entries in order.
A balanced walk leaves the list unchanged.

Form the \emph{reflected reversal} $W^*$ by reading $W$ backwards,
reflecting heights by $h\mapsto-h$ and swapping $\PP$ and $\QQ$.
Vertical steps keep their names. A push at $i$ becomes a pop at
$-i$, hence a pop of colour $1-i$. Reversing the word and
interchanging $\PP_i$ with $\QQ_{1-i}$ preserves each rule in
\eqref{eq:relations}. Thus for a prefix $W$, the reduced action
of $W^*$ pops the unmatched entries of $W$ in reverse order with
colours $i\mapsto1-i$. This may require a nonempty initial list.
If $W$ is balanced, so is $W^*$, and its arcs are the reversals
of those in $W$ by last-in, first-out matching within each colour.

Why use several heights? Take $W=\words{UPDPP}$ and $V=\words{PUPDP}$.
Both return to height zero and leave two $0$'s and one $1$.
Their lists are $(1,0,0)$ and $(0,1,0)$, respectively.
The reflected reversal $V^*=\words{QDQUQ}$ requests the colours
$1,0,1$ in that order. Trying to follow $W$ immediately by
$V^*$ fails at the first pop, since the two $0$'s block the $1$.

Translate each word to start and end at height $s$, called
its \emph{offset}. The translated $W$ pushes $s+1,s,s$ and the
translated $V^*$ requests $s+1,s,s+1$. In Table~\ref{tab:scans}
we use colours $1$ through $4$ and visit offsets $0$ through $5$ in each scan.

At the two \emph{full} offsets $2$ and $3$, use $W$ in the first scan
and $V^*$ in the second. At the other offsets keep only the
operations on colours $1$ through $4$ and perform them in
increasing colour order. For instance, at offset $0$ this
leaves one push of $1$ in the first scan and two pops of $1$
in the second. These boundary blocks ensure that every colour
occurs three times in each scan. We omit vertical steps from the table.

\begin{table}[htbp]
\centering
\small
\begin{tabular}{@{}ccccc@{}}
 \toprule
 & & First scan & \multicolumn{2}{c}{Second scan}\\
 \cmidrule(lr){3-3}\cmidrule(l){4-5}
 Offset $s$ & Block & Pushes & Pops & List after these pops\\
 \midrule
 $0$ & boundary & $1$   & $11$  & $1232243344$\\
 $1$ & boundary & $112$ & $122$ & $2343344$\\
 $2$ & full     & $322$ & $323$ & $3444$\\
 $3$ & full     & $433$ & $434$ & $4$\\
 $4$ & boundary & $44$  & $4$   & $\emp$\\
 $5$ & boundary & $\emp$ & $\emp$ & $\emp$\\
 \bottomrule
\end{tabular}
\caption{Two scans for $W=\words{UPDPP}$ and $V=\words{PUPDP}$.
Each digit denotes one colour. Read the entire push column
from top to bottom to form the list $111232243344$, then read
the pop column in the same direction.}
\label{tab:scans}
\end{table}

At offset $2$ in the second scan, underline the next entry to be removed.
\[
  2343\underline{3}44
  \xrightarrow{\QQ_3}\underline{2}34344
  \xrightarrow{\QQ_2}34\underline{3}44
  \xrightarrow{\QQ_3}3444 .
\]
Why is the first pop legal even though a $2$ remains?
The two $2$'s pushed after the first $3$ have already gone.
The remaining $2$ precedes every $3$.

Each colour $i$ is pushed at offsets $(i-1,i,i)$ and popped at
$(i-1,i-1,i)$. For $i\ge2$, replacing $i$ by $i-1$ shifts each
operation one block earlier. The shift depends only on the counts,
so we may vary the order within each full block. This freedom is
the key to Lemma~\ref{lem:scan}.

\begin{lemma}\label{lem:scan}
Fix $n\ge0$ and a finitely supported vector $p$ of nonnegative
integers. Let $C(n,p)$ be the number of prefixes of length $n$
with displacement zero and vector $p$. Then
\begin{equation}\label{eq:fixed}
                         C(n,p)t^n\le t^{-2}.
\end{equation}
\end{lemma}

\begin{proof}
Assume $C(n,p)>0$ and call any prefix counted by it a sample.
Set $p_i^*=p_{1-i}$ and choose $d\ge1$ so that the supports of
$p$ and $p^*$ lie in $[-d,d]$. For an integer $k>2d$, make two
scans through the same offsets,
\[
               s=1-d,\ldots,k+d,\qquad
               \text{full offsets } d+1,\ldots,k-d .
\]
At each offset $s$ we use a block that starts and ends at $s$.
The full offsets are exactly those for which $[s-d,s+d]$ lies in
$[1,k]$. In Table~\ref{tab:scans}, $d=1$, $k=4$, $p_0=2$ and
$p_1=1$. At each full offset choose two samples $W,V$ independently
of each other and of all previous choices. Use $W$ in the first
scan and $V^*$ in the second, translating both by $s$.
In reduced form these blocks push $p_{i-s}$ copies of $i$ in
the first scan and pop $p^*_{i-s}$ in the second, all with
$1\le i\le k$.
At each remaining (boundary) offset perform just the indicated
pushes or pops for $1\le i\le k$, in increasing
colour order, using shortest vertical moves from $s$, between
operations and back to $s$. Join consecutive offsets by one
upstep and descend to $1-d$ between scans.

To check legality we need to know when a pop of $i$ could be
blocked by an entry of $i-1$. In each reduced scan every colour
$1\le i\le k$ occurs $m=\sum_j p_j$ times, since the boundary
blocks include every nonzero term in the sum over offsets.
Number occurrences of each colour in the order of the scan.
For $i\ge2$ the occurrence of $i-1$ of any given rank is one
block earlier than that of $i$ of the same rank. This follows
from $(i-1)-(s-1)=i-s$ in both scans.

Induct on the pops. The $j$th pop of $i$ targets its push of
rank $m-j+1$. For $i\ge2$ the $j$th pop of $i-1$ has already
occurred. By last-in, first-out matching, only pushes of $i-1$
of ranks at most $m-j$ can remain. All precede the target
by the shift just proved.
Colour $1$ has no lower obstruction. This empties the list,
trivially so if $m=0$. Equality of domains in \eqref{eq:relations}
gives legality of the original blocks as well.

It remains to count the resulting loops. The samples have length
$n$ and the boundary blocks stay within $d+1$ levels of their
offsets. A fixed translation independent
of $k$ and the choices makes all heights nonnegative. Connect
both ends vertically to zero. Each scan has $k-2d$ full blocks,
$O(1)$ boundary steps and $k+O(1)$ connecting upsteps. The two
descents each take $k+O(1)$ steps. Hence the common length is
$N_k=2k(n+2)+O(1)$. The full blocks have known positions and
reflection is invertible, so
\[
          C(n,p)^{2(k-2d)}\le I_{1+N_k/2}.
\]
Raise both sides to the power $1/(2(k-2d))$ and let $k\to\infty$.
Since $N_k/(2(k-2d))\to n+2$, \eqref{eq:growth} gives
$C(n,p)\le t^{-(n+2)}$.
\end{proof}

For the counts in Table~\ref{tab:scans}, the length-$5$ samples are
exactly $\PP^r\U\PP\D\PP^{2-r}$ for $r=0,1,2$. Reaching height $1$
and returning leaves just three steps for pushes, one of which must
occur at height $1$. Each scan has two full blocks, so the independent
choices give $3^{2\cdot 2}=81$ distinct loops. Each has length $60$,
with $20$ steps in full blocks, $20$ in boundary blocks and $20$
in the ascents and descents connecting the blocks and closing the loop.

\begin{proof}[Proof of Proposition~\ref{prop:prefix}]
We must now allow both the length and the colours to vary.
Fix $m$ and take a finite family of zero-displacement prefixes
in $\pref_m$ of mass $M$. To distinguish the factors in an
ordered $q$-tuple, put a push before each of them and form
\[
                     \PP W_1\,\PP W_2\cdots\PP W_q .
\]
Each block preserves the earlier list and adds exactly $m+1$
unmatched entries. The unmatched pushes of ranks $1+j(m+1)$,
$0\le j<q$, identify the starts, even for empty $W_i$.
For example, if $m=3$ and $q=2$, the first and fifth surviving
pushes mark the two starts, whatever the lengths of the words.
Thus the words have mass $(tM)^q$. All blocks return to zero,
so the set of possible colours is fixed. Length and counts
are $O(q)$, giving only polynomially many pairs $(n,p)$.
Each contributes at most $t^{-2}$ by \eqref{eq:fixed}.
Taking $q$th roots and letting $q\to\infty$ yields $tM\le1$.
Taking the supremum over finite families proves \eqref{eq:single}.

For \eqref{eq:double}, concatenate $W\PP V$, translating $V$ to
start at the end of $W$. This is a zero-displacement prefix with
$m+l+1$ unmatched pushes. The $(m+1)$st unmatched push marks the
join, so the map is injective. Its extra step costs a factor $t$.
Applying \eqref{eq:single} and dividing by $t$ gives \eqref{eq:double}.
\end{proof}

The case $m=0$ gives a strict bound that we will use in
\secname{sec:further}.

\begin{corollary}\label{cor:subcrit}
We have $I(R)<\sqrt R$.
\end{corollary}
\begin{proof}
By \eqref{eq:single} the mass of all full-line loops is at most
$t^{-1}$. The loop $\D\U$ has weight $t^2$ and goes below zero.
Excluding it and using \eqref{eq:growth} gives
\[
       I(R)=t^2\sum_{W\in\halfloops}\wt(W)
                \le t^2(t^{-1}-t^2)<t=\sqrt R .\qedhere
\]
\end{proof}

\subsection{Matching the counts at a cut}\label{sec:match}

A \emph{cut} at time $s$ splits a walk after its first $s$ steps,
allowing either part to be empty. For a loop, the right part
prescribes the colour counts on the left. To estimate the mass
of prefixes with prescribed counts, we remove all their unmatched
pushes and ask where we can put them back. A new push at height
$i$ that stays on the list would obstruct a later pop of an earlier
entry of colour $i$ or $i+1$. This explains the two colours in the definition
below.

In a balanced walk $B$, write $H_s$ for the height after $s$
steps. An arc is \emph{active} at time $s$ if its push has
occurred but its pop has not. Let $X_i(s)$ count the active
arcs of colour $i$. For $0\le s\le |B|$ and $i\in\mathbb Z$ put
\[
                    d_i(s)=X_i(s)+X_{i+1}(s).
\]
Thus $d_i(s)$ counts the active arcs that would prevent an
unmatched push at $i$ if we were at that height. A \emph{visit}
at time $s$ has height $H_s$ and \emph{depth} $d_{H_s}(s)$.
It is \emph{free} if its depth is zero. Let $g_i(B)$ count free
visits to $i$ and put $g(B)=\sum_i g_i(B)$, counting both
endpoints.

\begin{lemma}\label{lem:free}
Every prefix is obtained uniquely from a balanced walk $B$
by inserting an arbitrary number of pushes at each free visit.
These inserted pushes are exactly the unmatched pushes.
\end{lemma}
\begin{proof}
Deleting unmatched pushes or both endpoints of any complete
arcs preserves displacement and all remaining matches. Indeed,
at each retained pop its partner is still present by induction,
and deletion creates no obstruction. Deleting all unmatched
pushes gives the unique balanced walk $B$, called the \emph{skeleton}.

A surviving push of $i$ cannot have been made during an arc
of $B$ of colour $i$ or $i+1$. It would have to be popped
before the former could close and would block the latter.
Conversely, insert pushes at free visits. While an arc of colour
$j$ is active no insertion of $j$ or $j-1$ is possible, so every
old pop keeps its partner. The surviving positions determine
all insertion multiplicities.
\end{proof}

For example, take $B=\words{UPDQ}$ from \secname{sec:walk},
now starting at zero. Its only arc has colour $1$ and joins
steps $2$ and $4$. The five visits are
\[
\begin{array}{c|ccccc}
 s       &0&1&2&3&4\\ \hline
 H_s     &0&1&1&0&0\\
 L_s     &\emp&\emp&(1)&(1)&\emp\\
 d_{H_s}(s)&0&0&1&1&0
\end{array}
\]
A push inserted at time $2$ would itself be removed by the final
pop. A push at time $3$ would block that pop. The free visits
are $0,1,4$, so all prefixes with this skeleton have the form
\[
             \PP^a\U\PP^b\PP\D\QQ\PP^c,\qquad a,b,c\ge0 .
\]
Of the $b+1$ consecutive pushes at height $1$, only the last
belongs to the skeleton.

Let $\bal=\pref_0$ be the family of balanced walks from zero.
To keep track of the number of unmatched pushes, multiply the
weight of each inserted push by $u$, where $0\le u<1$. Summing
over insertions at a free visit gives the factor
$\sum_{j\ge0}(ut)^j=(1-ut)^{-1}$. Since insertions preserve
displacement, the coefficient of $u^l$ on each left-hand side
below is the mass in Proposition~\ref{prop:prefix} with $l$
unmatched entries in the first prefix. Applying \eqref{eq:single}
and \eqref{eq:double} coefficientwise gives
\begin{align}
 \sum_{B\in\loops} \wt(B)(1-ut)^{-g(B)}
   &\le \frac{t^{-1}}{1-u},\label{eq:freesum}\\
 \sum_{\substack{B\in\bal,\ V\in\pref_m\\
                  \Delta B+\Delta V=0}}
         \wt(B)\wt(V)(1-ut)^{-g(B)}
   &\le \frac{t^{-2}}{1-u} \qquad (m\ge0).\label{eq:joint}
\end{align}
A loop with many free visits admits many such insertions. Taking
$u=1/2$ in \eqref{eq:freesum} therefore gives an exponential
bound on the mass of these loops,
\begin{equation}\label{eq:tail}
    \sum_{\substack{B\in\loops\\g(B)>b}}\wt(B)
                \le 2t^{-1}(1-t/2)^b\qquad (b\ge0).
\end{equation}

Now fix a skeleton $B$ and set $\theta=ut$ with $1/2\le u<1$.
Dividing the insertion weights by their sum $(1-\theta)^{-g(B)}$
gives a probability distribution. Since the total number of
insertions is unrestricted, the multiplicities at the free
visits are independent, each with geometric law
$(1-\theta)\theta^l$, $l\ge0$. Let $Z_i$ be the total number
inserted at height $i$. Different heights use disjoint visits,
so the $Z_i$ are independent. For $a=g_i(B)\ge1$ there are
$\binom{a+l-1}{l}$ ways to distribute $l$ pushes among the $a$
visits. Thus for $l\ge1$,
\begin{equation}\label{eq:point}
 \mathbb P(Z_i=l)=\binom{a+l-1}{l}(1-\theta)^a\theta^l
     \le \binom{a+l}{l}(1-\theta)^a\theta^l
     \le \frac{C_1}{\sqrt{a+l}} .
\end{equation}
The middle term is a point probability for a binomial variable
with $a+l$ trials and success probability $\theta$. Its maximum
occurs at $\lfloor(a+l+1)\theta\rfloor$, as seen by taking the
ratio of consecutive probabilities. Stirling's formula
\cite[Appendix~B.6]{FS} at this mode gives the last bound uniformly, since
$\theta\in[t/2,t]\subset(0,1)$. If $a=0$, a positive count is
impossible.

We apply this estimate to a cut where many colours have large
counts. The gain in the next lemma comes from multiplying one
factor of order $K^{-1/2}$ for each of these colours.

\begin{lemma}[Matching at a cut]\label{lem:cut}
For integers $N,K,L\ge1$, the mass of loops of length $N$ having a time
$s$ with $X_i(s)>K/2$ at $L$ or more distinct colours is at most
\begin{equation}\label{eq:cutbound}
                   C_2(N+1)^2 (C_3/\sqrt K)^L .
\end{equation}
\end{lemma}
\begin{proof}
Cut at any qualifying time $s$. Let $W$ be the left part and
$V$ the reflected reversal of the right part. Then $V$ is a
prefix of the reflected reversal of the whole loop. Each arc
crossing the cut leaves one unmatched push in each prefix, of
colour $i$ in $W$ and $1-i$ in $V$. Hence
\begin{equation}\label{eq:cutmatch}
     \Delta W+\Delta V=0,\qquad
         p_i(W)=X_i(s)=p_{1-i}(V)\quad(i\in\mathbb Z).
\end{equation}
The pair determines both loop and cut. We may therefore count
pairs subject only to these constraints and the large counts,
ignoring list order.

Fix $V$ with $m=|p(V)|\le N$ and at least $L$ counts exceeding
$K/2$. Fix a skeleton $B$ for $W$ with $\Delta B=-\Delta V$.
Before requiring the counts to match, allow arbitrary insertions
in $B$ and drop the length restriction. Fixing $|W|$ would fix
$\sum_i Z_i=|W|-|B|$ and couple the counts at different heights.
Take $u=N/(N+1)$, so that removing the factor $u^m$ will cost at
most a constant. Equation~\eqref{eq:cutmatch} prescribes the entire
vector $(Z_i)$ once $V$ is given. In particular the $L$ colours
can be chosen from $V$ alone. Let $D$ be any $L$ of the indices
$i$ for which $p_{1-i}(V)>K/2$. Independence and \eqref{eq:point}
give
\[
 \mathbb P\bigl(Z_i=p_{1-i}(V)\text{ for all } i\bigr)
 \le \prod_{i\in D}\mathbb P\bigl(Z_i=p_{1-i}(V)\bigr)
 \le (C_3/\sqrt K)^L .
\]
There is no need to sum over choices of $D$.
A full match forces $\sum_i Z_i=\sum_i p_{1-i}(V)=m$,
so every matching configuration carries the factor $u^m$.
Matching only the colours in $D$ need not fix this sum.
Restoring the
normalizing factor and removing $u^m$ bounds the mass for $W$ by
\[
          u^{-m}\wt(B)(1-ut)^{-g(B)}(C_3/\sqrt K)^L .
\]
Since $u^{-m}\le(1+1/N)^N\le e$, multiplying by $\wt(V)$
and summing by \eqref{eq:joint} gives at most
$et^{-2}(N+1)(C_3/\sqrt K)^L$ for each $m$. Summing over
$0\le m\le N$ proves \eqref{eq:cutbound}.
\end{proof}

The two factors of $N+1$ in \eqref{eq:cutbound} come from
$(1-u)^{-1}$ in \eqref{eq:joint} and the sum over $m$.
The cut itself costs no extra factor, since its time is $|W|$.

\begin{example}[Matching two colours]
Translate the loop in Figure~\ref{fig:example} to start at zero
and cut it after step $5$. The two prefixes are
\[
 W=\words{UPUPD},\qquad V=\words{DPUPD},
\]
with lists $(1,2)$ and $(-1,0)$, respectively. Deleting both
pushes of $W$ leaves $B=\words{UUD}$. All four visits are free.
Let $r_s$ be the number of pushes inserted at visit $s$.
\[
\begin{array}{c|cccc}
 s       &0&1&2&3\\ \hline
 H_s     &0&1&2&1\\
 \text{insertions} & r_0&r_1&r_2&r_3
\end{array}
\qquad
\begin{aligned}
 Z_0&=r_0,\\
 Z_1&=r_1+r_3,\\
 Z_2&=r_2 .
\end{aligned}
\]
By \eqref{eq:cutmatch}, the colours $-1$ and $0$ in $V$ require
one $2$ and one $1$ in $W$. Thus $r_0=0$, $r_2=1$ and
$r_1+r_3=1$. The two choices give $\words{UPUPD}$ and
$\words{UUPDP}$, with lists $(1,2)$ and $(2,1)$.
Both work with the original right part $\words{DQUQD}$.
With the right part $\words{QDQUD}$ the required counts are
unchanged, but only $(1,2)$ works, since the first pop of $2$
is blocked in $(2,1)$. This is where the count test can overestimate
the mass of loops.

To see the dependence on the size of the counts, keep $B$ and
replace $V$ by $V_k=\D\PP^k\U\PP^k\D$ for $k\ge1$. Its list
has $k$ copies of $-1$ followed by $k$ copies of $0$, so
$(Z_0,Z_1,Z_2)$ must equal $(0,k,k)$. There are $k+1$ ways to split
$k$ between the two visits to height $1$. Under the independent
insertion law the matching probability is therefore
\[
 \mathbb P(Z_0=0,Z_1=k,Z_2=k)
 =\underbrace{(1-\theta)}_{Z_0=0}
  \underbrace{(k+1)(1-\theta)^2\theta^k}_{Z_1=k}
  \underbrace{(1-\theta)\theta^k}_{Z_2=k}.
\]
Here $|B|=3$, $g(B)=4$ and $m=2k$. Multiplying by
$t^3(1-\theta)^{-4}u^{-2k}$ recovers $(k+1)t^{3+2k}$, the
weight of the $k+1$ possible left parts. For any skeleton,
\eqref{eq:point} bounds each of the two factors for $Z_1=k$
and $Z_2=k$ by $C_1/\sqrt{k}$. Their product is at most
$C_1^2/k$, the gain in Lemma~\ref{lem:cut} for $K=k$ and $L=2$.
\end{example}

\subsection{Visits at small depth}

We still need to find a cut to which Lemma~\ref{lem:cut} applies.
We begin with the current height. If $d_{H_s}(s)>K$, at least
one of the two colours $H_s,H_s+1$ has count greater than $K/2$.
The bound \eqref{eq:tail} controls visits of depth zero. To handle
depths up to $K$, we will delete arcs, reducing the depth at many
visits in a single operation.

\begin{lemma}[Covering a run]\label{lem:cover}
In a balanced walk, every visited height $i$ has a free visit.
In the subsequence of visits to $i$, each maximal consecutive
run of nonfree visits is covered by at most two arcs of colours
$i$ and $i+1$. Here an arc covers a visit if it is active at that
time.
\end{lemma}
\begin{proof}
Whenever the oldest active entry among $i,i+1$ has colour $i+1$,
its pop gives a free visit to $i$. All newer entries of these
colours must have gone by the pop rule. At the first visit to $i$
there has been no push of $i$, so this observation gives a free
visit if the first one is not already free.

At the start of a nonfree run choose the oldest such entry.
If its colour is $i+1$, its arc covers the run by the observation.
Otherwise its pop at $i-1$ leaves no active $i$. If any $i+1$
remains, the oldest now covers the rest of the run, again by
the observation. If none remains, the next visit to $i$, if any,
is free since neither colour can be pushed from below $i$.
\end{proof}

Both arcs are needed in Figure~\ref{fig:example}, with the
original starting height $-1$. The visits to height zero occur
at times $1,2,5,8,9$, with lists $\emp,(0),(0,1),(1),\emp$.
The arc $(2,7)$ covers times $2,5$ and the arc $(4,9)$ covers
times $5,8$. Neither covers all three. Deleting $(2,7)$ sends
the visits at times $2,5$ to times $1,4$ in the shorter loop.
Their depths drop from $1,2$ to $0,1$, respectively. The next
lemma uses this decrease to count visits of small depth.

\begin{lemma}[Deleting a covering arc]\label{lem:shallow}
Suppose $b\ge1$ and $K\ge0$ is an integer. If $g\le b$ for a
balanced walk and for every walk obtained from it by deleting
at most $K$ complete arcs, then the original walk has at most
\begin{equation}\label{eq:T}
                         T=b(4b+1)^K
\end{equation}
visits of depth at most $K$.
\end{lemma}
\begin{proof}
Induct on $K$, with $K=0$ immediate. By Lemma~\ref{lem:cover}
there are at most $g\le b$ visited heights, each with at most
$g_i+1$ nonfree runs. Hence at most $2b$ runs require at most
$4b$ covering arcs.

For each run and each covering arc, delete its two steps $a<a'$.
The visits it covers in this run have $a\le s<a'$ and map
injectively to times $s-1$ at the same height. Their depth drops
by one, since the arc has colour $i$ or $i+1$ at a run of height
$i$. All other matches persist by the deletion argument in
Lemma~\ref{lem:free}, so the hypothesis holds with $K-1$.
Adding the free visits and allowing overcounting gives at most
\[
                   b+4b\cdot b(4b+1)^{K-1}\le b(4b+1)^K
\]
visits of depth at most $K$.
\end{proof}

We choose $b$ large enough that the bound in \eqref{eq:tail}
survives the cost of recording up to $K$ deletions, and $K$
small enough that $T$ grows more slowly than any positive power
of $N$. For large $N$ put
\begin{equation}\label{eq:params}
     \ell=\log N,\qquad b=\ell^2,\qquad
     K=\left\lfloor\frac{\ell}{(\log\ell)^2}\right\rfloor .
\end{equation}
Call a loop \emph{exceptional} if it violates the hypothesis
of Lemma~\ref{lem:shallow} for these parameters. For some $c_1>0$
the mass of all exceptional loops of length at most $2N$ is at most
\begin{equation}\label{eq:exception}
      2t^{-1}(K+1)(2N)^{2K}(1-t/2)^b
                         \le \exp(-c_1\ell^2).
\end{equation}
Indeed, after deleting $q\le K$ arcs to leave more than $b$ free
visits, the shortened loop and the original push and pop positions
recover the input. There are at most $(2N)^{2q}$ position records,
and the input weighs $t^{2q}$ times the shortened loop. Apply
\eqref{eq:tail} and sum over $q$. The last inequality follows
from $K\ell=o(\ell^2)$. For all other loops \eqref{eq:T} gives
\begin{equation}\label{eq:smallT}
          \log T=O(\ell/\log\ell)=o(\ell) .
\end{equation}

\subsection{Many large counts at a common cut}\label{sec:near}

The preceding argument controls depth only at heights actually
visited. To test height $H_s+j$ at time $s$, we insert a vertical
excursion from $H_s$ to $H_s+j$ and back. Its midpoint is a
visit of depth exactly $d_{H_s+j}(s)$, since the list has not
changed. This turns a statement about several heights at a
single time into a question about visits of small depth.

Let $M_N$ be the mass of full-line loops of length $N$. With
$\ell$, $b$ and $K$ as in \eqref{eq:params}, fix
\begin{equation}\label{eq:chooseJ}
            0<\eta<\frac{1}{2\log(1/t)},\qquad
                     J=\lfloor\eta\ell\rfloor .
\end{equation}
For a loop of length $N$, consider the condition
\begin{equation}\label{eq:deep}
 \text{there is a time }s\text{ with }\
                 d_{H_s+j}(s)>K \quad\text{for every integer } |j|\le J .
\end{equation}

If this condition fails, we have many places to insert excursions
with shallow midpoints. The resulting loops usually have very
few places where those midpoints could be. Comparing the two
counts gives the following bound.

\begin{lemma}\label{lem:insert}
For fixed $\eta$ as in \eqref{eq:chooseJ}, the mass of loops
of length $N$ failing \eqref{eq:deep} is at most
$\exp(-c_2 K\ell)$ for some $c_2>0$ and all large $N$.
\end{lemma}
\begin{proof}
If \eqref{eq:deep} fails, each time $s$ has an offset $|j|\le J$
with $d_{H_s+j}(s)\le K$. Some fixed $j$ therefore works at
least $S=\lceil(N+1)/(2J+1)\rceil$ times. Choose $K$ of these
times, possible for large $N$, and at each insert
\[
       E_j=\begin{cases}
               \U^j\D^j & j\ge0,\\
               \D^{-j}\U^{-j} & j<0
            \end{cases}
            \,.
\]
Mark the midpoint, or the original visit for $j=0$. Each mark
has depth at most $K$ because the excursion preserves the list.
For fixed $j$ erase $|j|$ steps on either side of every mark
to recover the loop and the chosen visits. The erased intervals
are disjoint even for consecutive choices (Figure~\ref{fig:insert}).

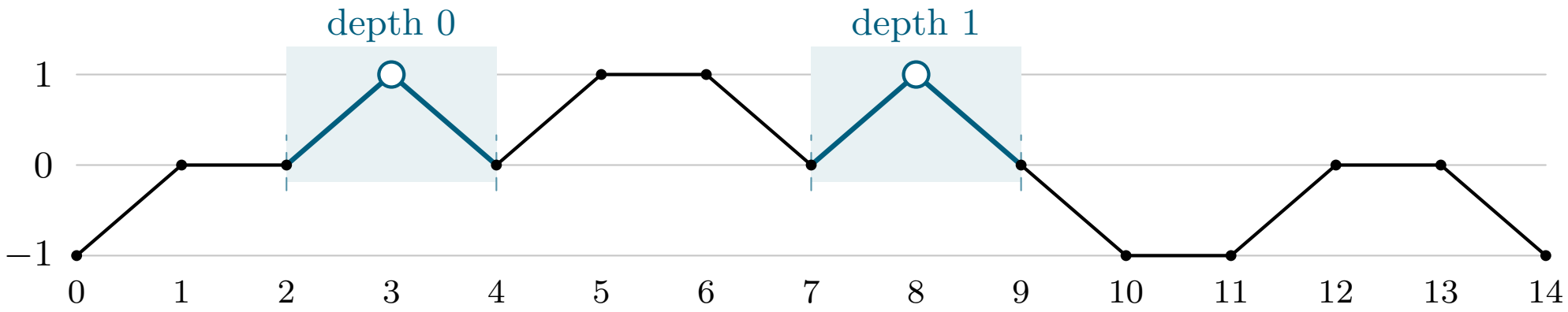
\begin{figure}[htbp]
\centering
\begin{tikzpicture}[x=.88cm,y=.76cm,line join=round,line cap=round]
 \foreach \y in {-1,0,1}{
    \draw[black!22,thin] (0,\y)--(14,\y);
    \node[left,font=\footnotesize] at (-.07,\y) {$\y$};
 }
 \foreach \x in {2,7}{
    \fill[lower!9] (\x,-.18) rectangle (\x+2,1.31);
    \draw[lower!65,thin,dashed] (\x,-.28)--(\x,.33)
                         (\x+2,-.28)--(\x+2,.33);
    \draw[lower,very thick] (\x,0)--(\x+1,1)--(\x+2,0);
    \fill[white] (\x+1,1) circle (3pt);
    \draw[lower,thick] (\x+1,1) circle (3pt);
 }
 \draw[thick] (0,-1)--(1,0)--(2,0)
        (4,0)--(5,1)--(6,1)--(7,0)
        (9,0)--(10,-1)--(11,-1)--(12,0)--(13,0)--(14,-1);
 \foreach \x/\y in {0/-1,1/0,2/0,4/0,5/1,6/1,7/0,9/0,10/-1,11/-1,12/0,13/0,14/-1}
    \fill (\x,\y) circle (1.3pt);
 \foreach \i in {0,...,14}
    \node[font=\scriptsize] at (\i,-1.40) {\i};
 \node[above,font=\footnotesize,lower] at (3,1.18) {depth $0$};
 \node[above,font=\footnotesize,lower] at (8,1.18) {depth $1$};
\end{tikzpicture}
\caption{Inserting $E_1=\U\D$ after steps $2$ and $5$ of the loop
in Figure~\ref{fig:example}. The lists at the two marked visits
are $(0)$ and $(0,1)$. At height $1$ only colours $1$ and $2$
contribute to depth, giving depths $0$ and $1$ at times $3$
and $8$ in the new loop. Erasing one step on each side of each circle
recovers both the original loop and the chosen times.}
\label{fig:insert}
\end{figure}

The output has length $N+2|j|K\le2N$ for large $N$ and weight
$t^{2|j|K}$ times the input weight. For a nonexceptional output
there are at most $T^K$ markings by Lemma~\ref{lem:shallow}, and
the total unmarked mass is at most $t^{-1}$ by \eqref{eq:single}.
For exceptional outputs use $(2N+1)^K$ markings and
\eqref{eq:exception}. Summing over $j$ and allowing for at least
$\binom{S}{K}$ choices per input bounds the mass of failures by
\begin{equation}\label{eq:marked}
   \frac{(2J+1)t^{-2JK}}{\binom{S}{K}}
       \left(t^{-1}T^K+(2N+1)^K\exp(-c_1\ell^2)\right).
\end{equation}
Since $\log S=\ell+O(\log\ell)$ and $\log K=O(\log\ell)$,
$\log\binom{S}{K}\ge K\log(S/K)=(1-o(1))K\ell$.
The parenthesis has logarithm $o(K\ell)$ by \eqref{eq:smallT}
and $K\ell=o(\ell^2)$. Thus the logarithm of \eqref{eq:marked}
is at most
\[
            -\bigl(1-2\eta\log(1/t)+o(1)\bigr)K\ell ,
\]
which proves the claim by \eqref{eq:chooseJ}.
\end{proof}

\subsection{Combining the estimates}\label{sec:finish}

Adjacent depths share a colour, so a large count may contribute
twice. For example, take $H_s=0$, $J=1$ and $K=4$. If the counts
at colours $-1,0,1,2$ are $2,3,2,3$, all three depths
$d_{-1}(s),d_0(s),d_1(s)$ equal $5$, but only two counts exceed
$K/2$. Taking the disjoint pairs $\{-1,0\}$ and $\{1,2\}$
guarantees two distinct large counts.

\begin{proof}[Proof of Theorem~\ref{thm:decay}]
For even $N$, use \eqref{eq:params} and \eqref{eq:chooseJ}.
We split the loops according to \eqref{eq:deep}. For those that
satisfy it, choose a witnessing time $s$. The offsets
$-J,-J+2,\ldots,J$ give $J+1$ disjoint pairs
$\{H_s+j,H_s+j+1\}$. Each contains a colour with $X_i(s)>K/2$.
Lemmas~\ref{lem:insert} and~\ref{lem:cut} give
\begin{equation}\label{eq:two}
          M_N\le e^{-c_2K\ell}
               + C_2(N+1)^2(C_3/\sqrt K)^{J+1}.
\end{equation}
Since $\log K\sim\log\ell$ and $J\sim\eta\ell$, the logarithm
of the second term in \eqref{eq:two} is
\[
  -\tfrac12(J+1)\log K+O(\ell)
             =-(\eta/2+o(1))\ell\log\ell .
\]
The first term is smaller, since $K/\log\ell\to\infty$.
Taking the supremum over the allowed $\eta$ gives
\begin{equation}\label{eq:looprate}
        \liminf_{\substack{N\to\infty\\N\ \mathrm{even}}}
        \frac{-\log M_N}{\logscale N}
                \ge \frac{1}{4\log(1/t)} .
\end{equation}

By \eqref{eq:growth}, $R=t^2\in[1/16,1/4]$. Translating the
half-line loops to start at zero embeds them in $\loops$.
Thus \eqref{eq:bona} and Proposition~\ref{prop:bijection} give
\[
                  a_nR^n\le I_{n+1}R^n\le M_{2n}.
\]
Now $\logscale{(2n)}\sim\logscale n$ and
$4\log(1/t)=2\log(1/R)$, so \eqref{eq:looprate} gives
\eqref{eq:rate}. For each fixed $p\ge0$ we have
$a_nR^n\le n^{-p-2}$ eventually, proving \eqref{eq:moments}.
\end{proof}

\section{Further consequences of the walk encoding}\label{sec:further}

\subsection{A sharper decay constant}

In \secname{sec:near} the trip to offset $j$ and back has
weight $t^{2|j|}$, which limits the width of the interval
in \eqref{eq:deep}. We can
increase the total weight available for each trip by allowing a
half-line loop at each level. We need to be able to recover
these extra loops from the marked junction.

\begin{corollary}\label{cor:stronger}
With $I$ as in \eqref{eq:skew},
\begin{equation}\label{eq:better}
 \liminf_{n\to\infty}\frac{-\log(a_nR^n)}{\logscale n}
       \ge \frac{1}{4\log(\sqrt R/I(R))}
       > \frac{1}{2\log(1/R)} .
\end{equation}
\end{corollary}
\begin{proof}
Let $\halfloops_{\le h}$ consist of the half-line loops of length
at most $h$. Replace an upstep by an upstep followed by such a
loop at the new height, and a downstep by such a loop followed
by a downstep. The two families
$\mathcal U_h=\U\halfloops_{\le h}$ and
$\mathcal D_h=\halfloops_{\le h}\D$ have the same mass
\[
  \beta_h=t\sum_{H\in\halfloops_{\le h}}\wt(H).
\]
By \eqref{eq:growth}, $\beta_h$ increases to $\beta=I(R)/t$ as
$h\to\infty$. The empty loop and $\U\D$ give $\beta>t$, while
Corollary~\ref{cor:subcrit} gives $\beta<1$.

For $j>0$, insert $j$ words from $\mathcal U_h$ followed by $j$
from $\mathcal D_h$, translated to the current height. Mark the junction
between the two groups. Each group contains $j$ factors,
but the two groups may differ in the number of steps.
Each factor is balanced, so the list
is unchanged at the mark and at the end. Reading outwards from the mark in either
direction, each half-line loop stays at or above its base.
Thus first visits to the $j$ successive lower levels determine
all factors and both ends. For $j<0$ apply the reflected reversal
of \secname{sec:scan} to the construction for $|j|$, recovering
the factors at successive higher levels. For $j=0$ mark the visit
itself.

At fixed $j$ this recovers every insertion, even at consecutive
chosen visits. For each choice of $K$ visits the summed weight
is multiplied by $\beta_h^{2|j|K}\ge\beta_h^{2JK}$. At fixed $h$
the added length is at most $2(h+1)JK=o(N)$, so the same bounds
on outputs up to length $2N$ apply. Replacing $t^{-2JK}$ in
\eqref{eq:marked} by $\beta_h^{-2JK}$ permits every
$0<\eta<1/(2\log(1/\beta_h))$. As in \secname{sec:finish}, take
the lower limit in $n$, then the supremum over $\eta$, and finally
let $h\to\infty$. This gives \eqref{eq:better}, with strict
improvement since $\beta>t$.
\end{proof}

\subsection{Algebraic independence of length sections}

Fix an integer $q\ge1$. The \emph{length sections} of $A$ are
the $q$ series obtained by retaining the terms in each residue
class modulo $q$. We will prove that they are \emph{algebraically
independent} over $\mathbb C(x)$, meaning that no nonzero
polynomial in $q$ variables with coefficients in $\mathbb C(x)$
vanishes on these series. For instance, when $q=2$ their sum is $A(x)$
and their difference is $A(-x)$. Near $x=R$ we can distinguish
these two functions if $A$ is singular at $R$ and analytic at
$-R$. For general $q$ the same idea leads us to study the
whole circle of convergence.

\begin{lemma}\label{lem:continue}
The series $A$ extends analytically across every point of
$|x|=R$ other than $R$. At $R$ all its derivatives have finite
left limits, but its formal Taylor series has radius zero.
\end{lemma}
\begin{proof}
Let $C(x)=\sum_{n\ge0}\binom{2n}{n}x^n/(n+1)$ count purely
vertical half-line loops by half-length. Splitting a nonempty
loop at its first return gives $C=1+xC^2$, so
$C(x)=2/(1+\sqrt{1-4x})$. Put $u(x)=xC(x)^2=C(x)-1$.
To separate the vertical steps from the list operations, we
claim that
\begin{equation}\label{eq:catalan}
                       I(x)/x=C(x)F(u(x))
\end{equation}
for a series $F$ with nonnegative coefficients.

In a half-line loop from zero record the horizontal steps and
their heights. The vertical steps between successive horizontal
steps form a \emph{gap}. Include also the initial and final gaps,
allowing empty gaps, and record the minimum height of each.
With no horizontal steps there is just one gap. The horizontal
data fix all list operations, so we can fill the gaps independently.
With weight $z$ per step and $x=z^2$, the series for a gap from
$a$ to $b$ with minimum $c$ is
\[
                  z^{a+b-2c}C(x)^{a+b-2c+1}.
\]
Split at the first visit to $c$. The first descents through
$a-c$ levels before it and the last ascents through $b-c$ levels
after it separate $a+b-2c+1$ independent Dyck excursions.

For $2m$ horizontal steps there are $2m+1$ gaps. Over these
gaps $\sum(a-c)=\sum(b-c)$ by zero displacement. Denote the
common value by $v$. Including the horizontal steps, a record
therefore contributes
\[
             z^{2m+2v} C(x)^{2v+2m+1}=C(x)u(x)^{m+v}.
\]
Only finitely many records contribute to each $m+v$, since
filling every gap by a shortest walk gives a representative
of length $2(m+v)$. Taking $[u^k]F(u)$ to be the number of
records with $m+v=k$ proves \eqref{eq:catalan} by
Proposition~\ref{prop:bijection}.

In fact $R<1/4$. Otherwise \eqref{eq:growth} gives $R=1/4$,
and the purely vertical loops give
$I(R)\ge RC(R)=1/2$, contrary to Corollary~\ref{cor:subcrit}.
Thus $C$ is analytic in a neighbourhood of the closed disk.
By nonnegativity and $I(R)<\infty$, $F$ converges at $u(R)$.
If $|x|=R$ and $x\ne R$, the constant and linear terms of $C$
have different arguments, so $|C(x)|<C(R)$ and
$|u(x)|<u(R)$. Equation~\eqref{eq:catalan} continues $I$ across
$x$. Since $|I(x)|\le I(R)<1$, \eqref{eq:skew} continues $A$ too.

At $R$ all the left limits exist by \eqref{eq:moments}. They
determine a formal Taylor series
$S(y)=\sum_{k\ge0}A^{(k)}(R^-)y^k/k!$. For real $y>0$ we may
sum its nonnegative terms in either order, giving
\[
 \sum_{k\ge0}\frac{A^{(k)}(R^-)}{k!}y^k
    =\sum_{n\ge0}a_n\sum_{k=0}^n\binom nk R^{n-k}y^k
    =\sum_{n\ge0}a_n(R+y)^n=+\infty .
\]
Thus $S$ has radius zero.
\end{proof}

A circle of convergence is a \emph{natural boundary} if the
function cannot be continued analytically across any point of it.
Bell and Mishna \cite[Question~3.4 of the preprint]{BM} asked
whether absolute convergence of all the derivative series on
the circle of convergence forces that circle to be a natural
boundary for a series with nonnegative integer coefficients and
positive finite radius. Here \eqref{eq:moments} gives absolute
convergence on $|x|=R$ at every order, yet
Lemma~\ref{lem:continue} gives analytic continuation across
every point of the circle except $R$.

We call $A(\zeta x)$, with $\zeta^q=1$, a \emph{rotation} of $A$.
At $x=R$ all rotations except $A(x)$ are analytic. We will show
that any nonzero polynomial relation among the rotations over
$\mathbb C(x)$ would force the formal Taylor series of $A$ at $R$
to converge.

\begin{corollary}\label{cor:sections}
For every integer $q\ge1$, the $q$ series
\[
              E_r(x)=\sum_{n\ge0}a_{qn+r}x^{qn+r},
                       \qquad 0\le r<q,
\]
are algebraically independent over $\mathbb C(x)$.
\end{corollary}
\begin{proof}
Let $\omega=e^{2\pi i/q}$. Grouping powers by their exponents
modulo $q$ gives
\[
                  A(\omega^j x)=\sum_{r=0}^{q-1}\omega^{jr}E_r(x)
                  \qquad(0\le j<q).
\]
The coefficient matrix is a Vandermonde matrix at the distinct
points $1,\omega,\ldots,\omega^{q-1}$, hence invertible.
It therefore suffices to prove algebraic independence of the
$q$ rotations on the left.

Suppose that some subfamily is algebraically dependent and
choose one of smallest size. Rotating $x$, we may assume it
contains $A(x)$. Clearing denominators and collecting powers of
$A(x)$ gives a polynomial relation in $A(x)$ whose coefficients
are polynomials in $x$ and the other rotations. These coefficients
are analytic near $R$ by Lemma~\ref{lem:continue}. At least one
is not identically zero there. Otherwise the identity theorem
would turn any nonzero coefficient polynomial into a relation
among the other rotations, contrary to minimality.

Take the left limits of all derivatives of the relation at $R$.
By Leibniz's rule this amounts to replacing $A(x)$ by $S(y)$
and each coefficient by its convergent Taylor series in $y=x-R$.
Thus $S$ is algebraic over the field of convergent Laurent series
in $y$, that is, quotients of convergent power series at zero
with nonzero denominator.

We explain why this would force $S$ to converge. Clear the
denominators of its minimal polynomial to obtain $P(y,S)=0$
with coefficients analytic at zero. In characteristic zero the
minimal polynomial has no repeated root, so the partial derivative
$P_Y(y,S)$ is a nonzero series. Let $s$ be the least exponent of
$y$ with nonzero coefficient in this series.
Choose $h>s$ and write $S=T+y^hV$ with $\deg T<h$. Set
\[
                      Q(y,Y)=y^{-h-s}P(y,T+y^hY).
\]
Expanding the numerator formally at $S$ gives
$y^hP_Y(y,S)(Y-V)$ modulo $y^{2h}$. Since $2h>h+s$, the
analytic coefficients of the numerator are divisible by $y^{h+s}$
and $Q(0,Y)$ is a nonzero multiple of $Y-V(0)$. The analytic
implicit function theorem \cite[Theorem~B.4]{FS} gives a convergent
solution with constant term $V(0)$. As $Q_Y(0,V(0))\ne0$, coefficient comparison
forces this solution to be $V$. Thus $S$ converges, contradicting
Lemma~\ref{lem:continue}.
\end{proof}

Theorem~\ref{thm:main} leaves open whether $A$ is
\emph{differentially algebraic}, that is, whether $A$ and finitely many of its derivatives
satisfy a nonzero polynomial relation over $\mathbb C(x)$.
For the series counting permutations that avoid both $1324$ and
$1432$, Nistal \cite[Theorem~1]{Nistal} ruled out all such relations,
proving differential transcendence.
Wang and Zhong \cite{WZ} gave another proof for the complementary
pair $\{4231,4123\}$ and proved differential transcendence for
$\{4123,4312\}$ and $\{4123,4231,4312\}$.

\medskip
\noindent\emph{Use of artificial intelligence.}
The authors used AI tools to explore proof strategies, check
mathematical arguments and examples, and draft and revise the
manuscript. The authors take full responsibility for its contents.

\clearpage
\phantomsection

\end{document}